\documentclass{amsart}
\usepackage[T1]{fontenc}
\usepackage{lmodern}
\usepackage{amssymb,graphicx,tikz}
\usepackage{microtype}
\usepackage[hidelinks]{hyperref}
\hypersetup{pdftitle={The action of SL2(Z) on primitive integer triples a + b =
c},
 pdfauthor={Carlos Cabrera, Dennis Sullivan, Alberto Verjovsky}}
\DeclareMathOperator{\rad}{rad}
\DeclareMathOperator{\Fix}{Fix}
\DeclareMathOperator{\ord}{ord}
\newcommand{\Z}{\mathbb Z}
\newcommand{\Q}{\mathbb Q}
\newcommand{\opL}{\mathsf L}
\newcommand{\opR}{\mathsf R}
\newcommand{\SL}{\mathrm{SL}}
\newcommand{\PSL}{\mathrm{PSL}}
\newtheorem{theorem}{Theorem}[section]
\newtheorem{proposition}[theorem]{Proposition}
\newtheorem{corollary}[theorem]{Corollary}
\theoremstyle{remark}
\newtheorem*{remark}{Remark}

\begin{document}

\title[The action of $\SL_2(\Z)$ on primitive triples]{The action of $\SL_2(\Z)$ on primitive\\ integer triples $a+b=c$}
\author[C. Cabrera]{Carlos Cabrera}
\address[Carlos Cabrera]{Unidad Cuernavaca, Instituto de Matemáticas, UNAM, Mexico.}
\email{carloscabrerao@im.unam.mx}
\author[D. Sullivan]{Dennis Sullivan}
\address[Dennis Sullivan]{Mathematics Department, Stony Brook University, USA.}
\email{dennis@math.sunysb.edu}
\author[A. Verjovsky]{Alberto Verjovsky}
\address[Alberto Verjovsky]{Unidad Cuernavaca, Instituto de Matemáticas, UNAM, Mexico.}
\email{alberto@matcuer.unam.mx}
\dedicatory{In memory of William P. Thurston}

\begin{abstract}
We give two equivalent formulations of the $abc$ conjecture over $\Q$,
one on the Calkin--Wilf tree and the other in the hyperbolic plane.
This paper does not prove the $abc$ conjecture.
Both formulations arise from the action of $\SL_2(\Z)$
on signed primitive triples $a+b=c$. On the tree of positive triples, the
conjecture takes the form of a bound uniform over all finite paths from the
root. In the hyperbolic plane, it bounds the displacement of $i$ in terms of the
primes at which a vertex of the corresponding Farey triangle has the same
reduction as $[1:2]$.

We identify the tree of positive triples with a component of the dual
Farey tree cut along one edge. Assuming rational $abc$, we prove that
$\log c/\log\rad(abc)$ tends to $1/3$ on every eventually periodic
branch whose repeating block contains both elementary additions.
Under the same assumption, the estimates of Ribenboim and Walsh for
Fibonacci and Lucas numbers give
$\log\rad(\Phi_n)/\log\Phi_n\to 1/2$, where $\Phi_n$ counts the fixed
points of the $n$th iterate of Arnold's cat map. The same $\Phi_n$ is
the order of the torsion subgroup of the first homology of the
$n$-fold cyclic cover of the figure-eight knot complement.
\end{abstract}

\maketitle

\section{Introduction}
On December 7, 1971, the day they first met, Bill Thurston and Dennis Sullivan
spent several hours painting a simple closed curve on a corridor wall in the
mathematics department at Berkeley. Thurston, then a graduate student, had
brought a drawing. What surprised Sullivan was that all the
strands in the drawing belonged to a single curve. By the time they had finished
painting it, they had become friends. Sullivan recalls their meeting in \emph{A
Decade of Thurston Stories} \cite{sullivan}. A photograph of the mural appears
in \cite{mural}.

Mark three points on a horizontal line in the plane and label their
positions $1,2,3$ from left to right. First interchange the points at
$1$ and $2$ by a counterclockwise half-turn about their midpoint.
Then interchange the points now at $2$ and $3$ by a clockwise half-turn
about their midpoint. Each interchange is a half-twist, or elementary
braiding, realized by an isotopy from the identity supported in a disk
that misses the third point. The composition of the two final
homeomorphisms is the \lq\lq Turkish taffy machine.\rq\rq\ Starting with a
small loop enclosing the interval $[2,3]$ and leaving $1$ outside,
Thurston applied this composition over and over. Each image was still
a simple closed curve. Drawing the next one became quite a problem.

To paint the curve, Thurston and Sullivan drew it a piece at a time, in small
rectangles crossed by nearly parallel arcs. Where two families of $a$ and $b$
strands joined a single family of $c$ strands, the ends had to match. Thus the
equation
\[
                         a+b=c
\]
arose in the very act of drawing the curve. This local condition accounts for
every strand at a junction. Whether the strands form a single closed curve
depends also on how they are joined elsewhere.

\begin{figure}[ht]
\centering
\newcommand{\drawloop}[4]{%
\begin{tikzpicture}[x=#4cm,y=#4cm,line width=.78pt]
\pgfmathtruncatemacro{\total}{#1+#2}
\pgfmathtruncatemacro{\last}{2*\total-1}
\pgfmathtruncatemacro{\stop}{\total-1}
\foreach \i in {0,...,\last}{
\pgfmathtruncatemacro{\xx}{\i+9*(\i>=#1)+9*(\i>=\total)+9*(\i>=\total+#1)}
\coordinate (P\i) at (\xx,0);}
\draw[gray!65,line width=.35pt] (-3,0)--(\last+30,0);
\foreach \i in {0,...,\stop}{
\pgfmathtruncatemacro{\j}{\last-\i}
\pgfmathsetmacro{\rr}{(\j+9*(\j>=#1)+9*(\j>=\total)+9*(\j>=\total+#1)-\i-9*(\i>=#1))/2}
\draw (P\i) arc[start angle=180,end angle=#3,radius=\rr];}
\pgfmathtruncatemacro{\endleft}{#1-1}
\pgfmathtruncatemacro{\endright}{\total+#1-1}
\pgfmathtruncatemacro{\first}{2*#1}
\pgfmathtruncatemacro{\other}{360-#3}
\foreach \i in {0,...,\endleft}{
\pgfmathsetmacro{\rr}{#1+4-\i}
\draw (P\i) arc[start angle=180,end angle=\other,radius=\rr];}
\foreach \i in {\first,...,\endright}{
\pgfmathtruncatemacro{\j}{\last+2*#1-\i}
\pgfmathsetmacro{\rr}{(\j+27-\i-9-9*(\i>=\total))/2}
\draw (P\i) arc[start angle=180,end angle=\other,radius=\rr];}
\foreach \x/\k in {#1+4/1,\total+13/2,\total+#1+22/3}{
\fill (\x,0) circle[radius=3.05];
\node[white] at (\x,0) {\tiny $\k$};}
\end{tikzpicture}}
\begin{minipage}[b]{.49\linewidth}\centering
\drawloop{8}{13}{0}{.078}\par\small (a) $8+13=21$
\end{minipage}\hfill
\begin{minipage}[b]{.49\linewidth}\centering
\drawloop{9}{16}{360}{.070}\par\small (b) $9+16=25$
\end{minipage}
\caption{(a) Three applications of the two half-twists, with the arcs
straightened to semicircles. (b) A curve in the spirit of the Berkeley
mural. From left to right the four intervals contain $8,13,8,13$
crossings in (a) and $9,16,9,16$ in (b).}
\label{fig:curve}
\end{figure}
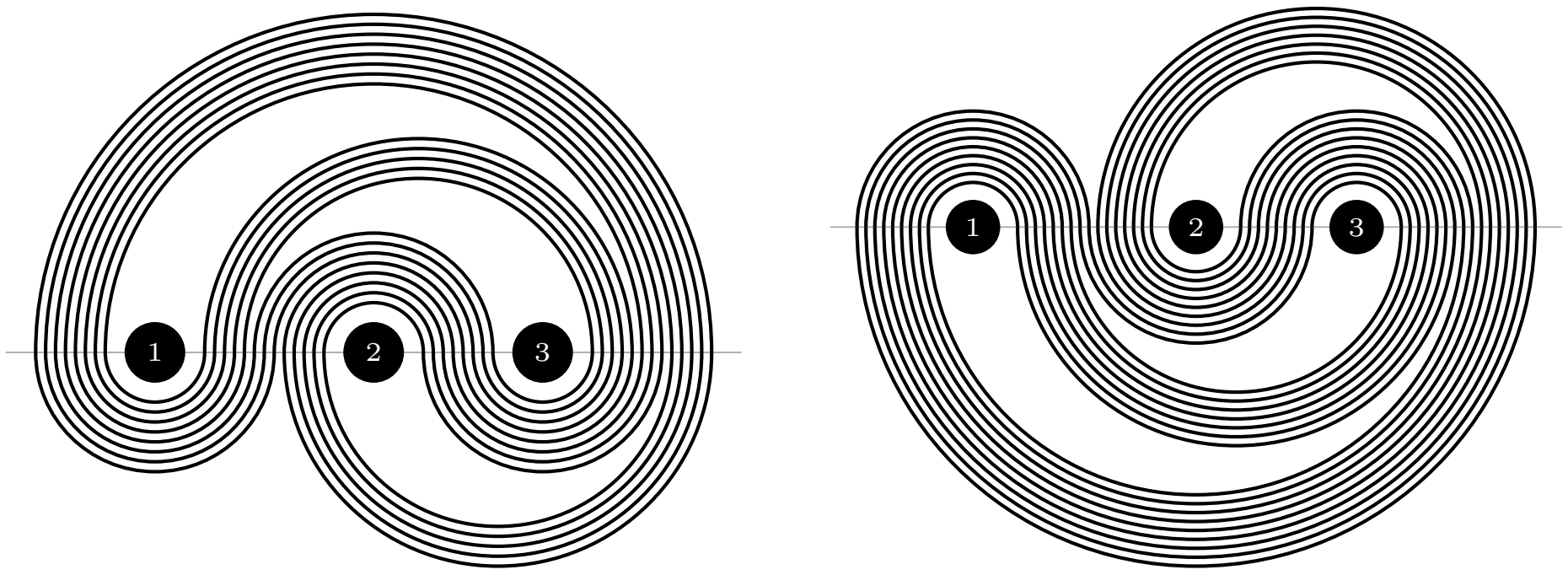

To read Figure~\ref{fig:curve}, count the arcs on the two sides of
the horizontal line. On the left, eight arcs pass below $1$ and thirteen
below $3$. Above the line, all twenty-one arcs pass over $2$.
This is the third image of the initial loop under the composition,
up to isotopy fixing the marked points. The successive counts at the
two outer points, in left-to-right order, are
\[
 (0,1)\longmapsto(1,2)\longmapsto(3,5)\longmapsto(8,13).
\]
Section~\ref{sec:farey} derives these counts from the two half-twists.
The drawing on the right illustrates the same addition rule with
$9+16=25$. It is a different example, outside this sequence.

Why is each drawing a single curve? Suppose the two adjacent families
have $r$ and $s$ nested arcs, and the opposite family has $c=r+s$.
Number the crossings from $0$ to $2c-1$ from left to right. The two
adjacent families pair $i$ with $2r-1-i$ modulo $2c$ and the opposite
family pairs $j$ with $2c-1-j$. Following these pairings in order
adds $2s$ modulo $2c$. Each pairing reverses parity, so each component
gives exactly one orbit on the even crossings. There are
$\gcd(s,c)=\gcd(r,s)$ components. In both drawings this number is one.

In the years that followed, Sullivan often drew successive images of the curve
in his lectures. The Fibonacci numbers appeared in the counts of strands. Nearly
forty years after the painting session, on a visit to Berkeley, he was presented
with a framed enlargement of a photograph of the mural, which had finally been
painted over. The photograph hangs in his office at Stony Brook.

More than fifty years later, following a talk on Thurston's curve,
Sullivan remarked that Arnold's cat map preserves the integral
solutions of the equation $a+b=c$ underlying the $abc$ conjecture.
This observation motivated the present work.
As we show in Section~\ref{sec:farey}, the two half-twists lift to
Dehn twists on the torus. In a suitable basis of first homology their
matrices are precisely the two elementary additions whose product
is Arnold's cat matrix.
The two additions
that make up this action lead to a tree of triples and, through the fractions
associated with them, to the Farey tessellation. Could one obtain the $abc$
inequality by induction on this tree?

It is a fitting tribute to Thurston's mathematical imagination that a
simple closed curve he drew as a young mathematician should, more than
half a century later, suggest a geometric approach to a fundamental
problem in number theory.

A \emph{primitive triple} is an ordered triple $(a,b,c)$ of positive integers
with $a+b=c$ and $\gcd(a,b)=1$. Its entries are then pairwise coprime. Triples
of integers $(a,b,a+b)$ with $\gcd(a,b)=1$ and arbitrary signs, a zero entry
allowed, will be called \emph{signed primitive triples}. For a positive integer
$n$ let $\rad(n)$ be the product of its distinct prime divisors, with
$\rad(1)=1$. The $abc$ conjecture of Masser and Oesterl\'e \cite{Ma,Oe} asserts
that for each $\varepsilon>0$ there is a constant $K_\varepsilon$ such that
every primitive triple satisfies
\begin{equation}\label{abc}
 c\le K_\varepsilon\,\rad(abc)^{1+\varepsilon}.
\end{equation}
We call this statement \emph{rational $abc$}, to distinguish it from the $abc$
conjecture over number fields.

Equivalently, for every $\delta>0$, the inequality
\[
 c>\rad(abc)^{1+\delta}
\]
has only finitely many primitive solutions. On the tree, this means that beyond
some level depending on $\delta$, every vertex satisfies
$c\le\rad(abc)^{1+\delta}$. The level must be the same for all branches
(Theorem~\ref{treeuniform}). The example in Section~\ref{sec:radical} shows why
a step from a parent to a child can increase $c$ and decrease the radical at the
same time.

There is also a geometric way to read the two sides of \eqref{abc}. To each
vertex of the tree corresponds a Farey triangle. A prime divides $abc$ precisely
when one of the three vertices of this triangle has the same reduction modulo
that prime as $[1:2]$. The logarithm of $c$ differs by a bounded amount from
half the hyperbolic displacement in Theorem~\ref{thm:hyperbolic-abc}. Thus the
conjecture asks for a single bound on displacement in terms of these primes,
valid for all the words in the two elementary additions.

Along a branch one can ask how much of the growth of $abc$ is
accounted for by its distinct prime factors. We call
$q(a,b,c)=\log c/\log\rad(abc)$ the \emph{quality} of a triple.
Theorem~\ref{thm:periodic} and Corollary~\ref{cor:branch} give a
conditional answer for eventually periodic branches. The estimates
depend on the repeating block and the initial triple. The uniformity
required in Theorem~\ref{treeuniform} remains an open question.

\section{The action on triples}
Arnold's cat map is the automorphism of the torus $\mathbb R^2/\Z^2$ induced by
the matrix
\[
 A=\begin{pmatrix}2&1\\1&1\end{pmatrix}.
\]
The action on triples comes from the action of $A$ on the lattice $\Z^2$.
Identify $(a,b)$ with $(a,b,a+b)$. Multiplying the column $(a,b)^t$ by $A$ gives
$(a+c,c)^t$, so
\begin{equation}\label{cat}
 A(a,b,c)=(a+c,c,a+2c).
\end{equation}
The new triple is primitive because $\gcd(a+c,c)=\gcd(a,c)=1$. Since $\det A=1$,
the transformation is invertible on the lattice of all integral solutions of
$a+b=c$, and its forward iterates preserve positivity.

On primitive triples define the two operations
\[
 \opL(a,b,c)=(a,c,a+c),\qquad \opR(a,b,c)=(c,b,b+c).
\]
On the first two coordinates they are given by the matrices
\[
 \opL=\begin{pmatrix}1&0\\1&1\end{pmatrix},\qquad
 \opR=\begin{pmatrix}1&1\\0&1\end{pmatrix},
\]
and $A=\opR\opL$, with $\opL$ applied first.

\begin{proposition}\label{prop:tree}
Every primitive triple is obtained from $(1,1,2)$ by a unique finite sequence of
the operations $\opL$ and $\opR$, the empty sequence included.
\end{proposition}
\begin{proof}
The operation $\opL$ produces a triple with $a<b$, and $\opR$ one with $a>b$. In
particular $(1,1,2)$ is not obtained from any nonempty sequence, and for every
other primitive triple the last operation is determined: it is $\opL$ if $a<b$
and $\opR$ if $a>b$. The corresponding predecessors are $(a,b-a,b)$ and
$(a-b,b,a)$. Each is primitive and has largest entry smaller than $c$, so after
finitely many steps we reach a triple with $a=b$, which by coprimality is
$(1,1,2)$. Reversing the steps gives existence, and since each step was forced,
the sequence is unique.
\end{proof}

\begin{figure}[htbp]
\centering
\includegraphics[width=\linewidth]{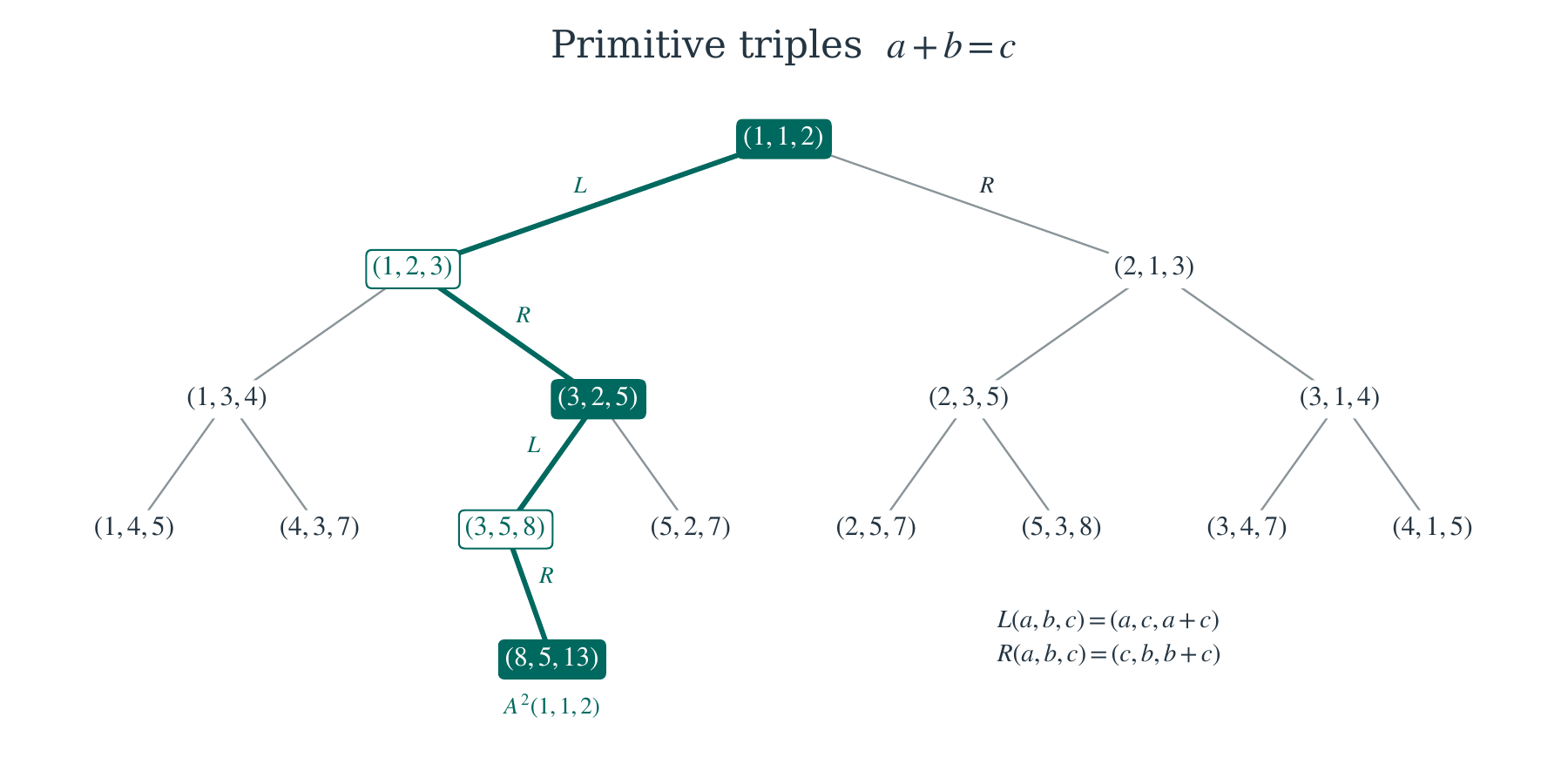}
\caption{The tree of primitive triples. Each left edge applies $\opL$ and each
right edge applies $\opR$. Along the highlighted path, each pair of successive
steps $\opL,\opR$ applies the cat matrix $A=\opR\opL$. The filled vertices are
$o=(1,1,2)$, $Ao=(3,2,5)$ and $A^2o=(8,5,13)$.}
\label{fig:triple-tree}
\end{figure}

This is the subtractive Euclidean algorithm. Regarding $\opL$ and $\opR$ as the
two edges from each triple to its children gives a rooted binary tree, which
under $(a,b,c)\mapsto a/b$ becomes the Calkin--Wilf tree of positive rational
numbers \cite{CW}. Figure~\ref{fig:triple-tree} shows the path obtained by
alternating $\opL$ and $\opR$ from the root.

\section{The integral group and the positive cone}\label{sec:cone}
The group $\SL_2(\Z)$ consists of the $2\times2$ integral matrices of
determinant one. On the lattice of signed triples $(a,b,a+b)$ it acts by
\[
 \begin{pmatrix}p&q\\r&s\end{pmatrix}\cdot(a,b,a+b)
 =(pa+qb,\,ra+sb,\,(p+r)a+(q+s)b).
\]
The matrix and its inverse have integral entries, so the two transformed
coordinates generate the same ideal of $\Z$ as $a,b$, and signed primitive
triples go to signed primitive triples. The action on them is transitive: if
$av-bu=1$, the matrix with columns $(a,b)^t$ and $(u,v)^t$ carries $(1,0,1)$ to
$(a,b,a+b)$.

A matrix in $\SL_2(\Z)$ carries every primitive triple to a triple with positive
entries exactly when its entries are nonnegative. For necessity, apply each row
to $(n,1)^t$ and to $(1,n)^t$ with $n$ large. For sufficiency, note that each
row of a nonnegative matrix of determinant one has a positive entry. The
inverse $A^{-1}$, for example, takes $(1,1,2)$ to $(0,1,1)$.

Every nonnegative integral matrix of determinant one is a product of $\opL$ and
$\opR$, the empty product being the identity, and the word is unique. For
existence, observe that unless the matrix is the identity, one row dominates the
other in both coordinates. If $p>r$ and $s>q$, then $1=(p-r)s+r(s-q)$ forces
$s=p=1$ and $r=q=0$, while the opposite strict crossing $p<r$, $s<q$ gives a
negative determinant. Subtracting the smaller row from the larger one is left
multiplication by $\opL^{-1}$ or $\opR^{-1}$. This preserves nonnegativity and
lowers the sum of the entries, so the process ends at the identity. For
uniqueness, note that the second row of $\opL M$ is the sum of the rows of $M$
and so has the larger entry sum, while for $\opR M$ the first row has the larger
entry sum. The first letter of a nonempty word is therefore determined by the
matrix. A nonempty word has entry sum at least three, so it is not the identity,
and induction on the entry sum gives uniqueness.

A matrix in $\SL_2(\mathbb R)$ is hyperbolic if its eigenvalues have distinct
moduli, equivalently if the absolute value of its trace exceeds two. A word
containing both $\opL$ and $\opR$ has all entries positive, because $\opL\opR$
and $\opR\opL$ do and multiplying a positive matrix by either generator on
either side keeps it positive. Since its off-diagonal entries are positive and
its determinant is one, the product of its diagonal entries is at least two, so
its trace is at least three. The pure powers $\opL^k$, $\opR^k$ have trace two.
Each hyperbolic matrix in $\SL_2(\Z)$ with nonnegative entries is therefore a
word $W$ containing both letters, and it determines an infinite path from the
root $o=(1,1,2)$ through the vertices $W^no$, $n\ge1$, obtained by applying the
letters of $W$ from right to left and repeating this sequence.

\section{The radical under one step}\label{sec:radical}
Write $\rho(w)=\rad(abc)$ for $w=(a,b,c)$. Pairwise coprimality gives
\begin{equation}\label{edges}
 \frac{\rho(\opL w)}{\rho(w)}=\frac{\rad(a+c)}{\rad(b)},\qquad
 \frac{\rho(\opR w)}{\rho(w)}=\frac{\rad(b+c)}{\rad(a)}.
\end{equation}
Indeed, $\opL$ keeps $a$ and $c$ and replaces $b$ by $a+c$, which is coprime to
both; the calculation for $\opR$ interchanges $a$ and $b$.

Along the edge $\opL(1,7,8)=(1,8,9)$ the largest entry increases from $8$ to $9$
while the radical decreases from $14$ to $6$. A second step gives
$\opR(1,8,9)=(9,8,17)$, whose radical is $102$. Thus even the condition
$c>\rad(abc)$ can be gained and lost on successive edges.

For a fixed $\varepsilon>0$ write
\[
 \mathcal D_\varepsilon(a,b,c)=\log c-(1+\varepsilon)\log\rad(abc),
\]
where $\log$ is the natural logarithm. By \eqref{edges}, its change along a left
edge is
\[
 \mathcal D_\varepsilon(\opL w)-\mathcal D_\varepsilon(w)
 =\log\frac{a+c}{c}
 -(1+\varepsilon)\log\frac{\rad(a+c)}{\rad(b)},
\]
and the change along a right edge is obtained by interchanging $a$ and $b$. On
the edge from $(1,7,8)$ to $(1,8,9)$ both terms on the right are positive, so an
induction requiring $\mathcal D_\varepsilon$ to decrease at every step fails.

For an edge from $w$ to $w'$ put $\Delta_\varepsilon(w,w')=\mathcal
D_\varepsilon(w')-\mathcal D_\varepsilon(w)$.

\begin{theorem}[The conjecture on the tree]\label{treeuniform}
Let $o=(1,1,2)$ be the root. The following statements are equivalent.
\begin{enumerate}
\item Rational $abc$ holds.
\item For each $\varepsilon>0$ there exists $B_\varepsilon$ such that every
finite path $o=w_0,w_1,\ldots,w_k$ from the root satisfies
\[
 \sum_{j=1}^k\Delta_\varepsilon(w_{j-1},w_j)\le B_\varepsilon ,
\]
with the same constant for every length $k$ and every choice of left and right
edges.
\item For every $\delta>0$, only finitely many vertices $w=(a,b,c)$ satisfy
\[
 c>\rad(abc)^{1+\delta}.
\]
\end{enumerate}
\end{theorem}
\begin{proof}
The sum in (2) telescopes to $\mathcal D_\varepsilon(w_k)-\mathcal
D_\varepsilon(o)$, where $\mathcal D_\varepsilon(o)=-\varepsilon\log2$. By
Proposition~\ref{prop:tree} every primitive triple occurs as an endpoint, so the
optimal upper bound for the sums, allowing $+\infty$, is
\[
 \varepsilon\log2+
 \log\sup_{(a,b,c)}\frac{c}{\rad(abc)^{1+\varepsilon}},
\]
the supremum being over all primitive triples. This proves the equivalence of
(1) and (2).

Assume (1) and fix $\delta>0$. At a vertex satisfying the strict inequality in
(3), \eqref{abc} with $\varepsilon=\delta/2$ gives
\[
 \rho(w)^{1+\delta}<c\le K_{\delta/2}\rho(w)^{1+\delta/2}.
\]
Dividing by $\rho(w)^{1+\delta/2}$ gives $\rho(w)^{\delta/2}<K_{\delta/2}$. This
bounds $\rho(w)$ and hence $c$ in terms of $\delta$. Each $c$ admits only
finitely many decompositions into two positive summands.

Conversely, assume (3) and take $\delta=\varepsilon$. Outside the finite set of
exceptional vertices, $c\le\rho(w)^{1+\varepsilon}$. Taking $K_\varepsilon$ to
be the maximum of $1$ and the ratios $c/\rho(w)^{1+\varepsilon}$ at the
exceptional vertices gives \eqref{abc} everywhere.
\end{proof}

\begin{remark}
Each level of the tree is finite. Thus (3) is equivalent to the existence, for
each $\delta>0$, of a level $n_\delta$ beyond which $c\le\rad(abc)^{1+\delta}$
on every branch. Allowing the level to depend on the branch would leave open the
possibility of exceptional vertices on infinitely many different branches at
arbitrarily large depths.
\end{remark}

\section{The branch with first entry one}\label{sec:branch}
For $k\ge0$, successive left edges give
\[
 \opL^k(1,1,2)=(1,k+1,k+2).
\]
Taking $k=2^m-2$ with $m\ge1$ (for $m=1$ this is the root) gives the triple
$(1,2^m-1,2^m)$. Its radical is $2\rad(2^m-1)$, since $2^m-1$ is odd. On these
vertices alone, \eqref{abc} would give
\[
 \rad(2^m-1)\ge \frac{1}{2}K_\varepsilon^{-1/(1+\varepsilon)}
                    2^{m/(1+\varepsilon)}.
\]
Equivalently, putting $\delta=\varepsilon/(1+\varepsilon)$, for each
$0<\delta<1$ there would be a constant $C_\delta>0$ such that
\[
 \rad(2^m-1)\ge C_\delta\,2^{(1-\delta)m}\qquad(m\ge1).
\]
Since $\rad(2^m-1)\le 2^m-1$, this would imply
\[
 \lim_{m\to\infty}\frac{\log\rad(2^m-1)}{m\log 2}=1.
\]
Writing $N_m=2^m-1$, we have $\log N_m=m\log 2+o(1)$. Hence the asserted limit
is equivalent to $\log(N_m/\rad(N_m))=o(m)$. The limit thus measures the
contribution of repeated prime factors along this subsequence of the left
branch.

\section{The three-point inequality}\label{sec:vojta}
The fraction $t=a/c$ records both sides of \eqref{abc}. Its logarithmic
height is $\log c$, and a prime divides $a$, $b$ or $c$ precisely when
$t$ reduces to $0$, $1$ or $\infty$, respectively. This gives Vojta's
formulation of rational $abc$ on the projective line \cite{voj}.

Write $X=\mathbb P^1_{\Q}$ and $D=[0]+[1]+[\infty]$. For
$P=[u:v]\in X(\Q)\setminus D$ take coprime integral coordinates and put
$h(P)=\log\max(|u|,|v|)$. At a prime $\ell$ the intersection multiplicity
with $D$ is $\ord_\ell|u(v-u)v|$. Truncating each positive multiplicity
at one gives
\[
 N^{(1)}(D,P)=\sum_{\ell:\,\bar P\in\bar D}\log\ell
             =\log\rad|u(v-u)v|.
\]
For instance, $1/9$ meets $1$ at $2$ with multiplicity three and
$\infty$ at $3$ with multiplicity two. Truncation replaces $\log72$
by $\log6$.

For $P=[a:c]$ the ordinary counting function retains each multiplicity.
Thus
\[
\begin{aligned}
 N(D,P)&=\sum_{\ell\mid abc}\ord_\ell(abc)\log\ell=\log(abc),\\
 N(D,P)-N^{(1)}(D,P)
 &=\sum_{\ell\mid abc}(\ord_\ell(abc)-1)\log\ell.
\end{aligned}
\]
The bound $h(P)\le N(D,P)$ follows from $c\le abc$.
Truncation removes exactly the contribution of the repeated prime
factors, while the height on the left remains $\log c$.

Since $K_X=\operatorname{div}(dt)=-2[\infty]$ and
$\operatorname{div}(t(t-1))=[0]+[1]-2[\infty]$, we have
$K_X+D\sim[\infty]$. Thus $h_{K_X+D}=h+O(1)$, and Vojta's conjectural truncated inequality
\begin{equation}\label{truncated}
 h_{K_X+D}(P)\le N^{(1)}(D,P)+\eta h(P)+O_\eta(1)
 \qquad(0<\eta<1)
\end{equation}
at $P=[a:c]$ reads $(1-\eta)\log c\le\log\rad(abc)+O_\eta(1)$.
Taking $\eta=\varepsilon/(1+\varepsilon)$ gives precisely \eqref{abc}.
Conversely, for arbitrary $P$ the integers $u,v-u,-v$ sum to zero.
Their absolute values form a primitive triple after reordering, with
largest entry between $e^{h(P)}$ and $2e^{h(P)}$. Hence \eqref{abc}
implies \eqref{truncated} uniformly on $X(\Q)\setminus D$.

\subsection*{Pullback by a Belyi map}
A Belyi map is a finite morphism to the projective line with branch values in
$\{0,1,\infty\}$ \cite{bel}. For example, squaring $t=u/v$ gives
$u^2+(v-u)(v+u)=v^2$. The extra factor $v+u$
comes from the second inverse image of $1$. The double zeros and poles
of $t^2$ contribute only once to the reduced inverse image of $D$.
Riemann--Hurwitz explains why the reduced divisor also occurs
on the height side of the inequality.

\begin{proposition}\label{belyiprop}
Let $f:C\to X$ be a finite morphism over $\Q$ from a smooth projective
geometrically connected curve, with all branch values in $D$.
Put $\tilde D=(f^*D)_{\rm red}$ and $D_\infty=f^*[\infty]$. Then
$K_C+\tilde D\sim f^*(K_X+D)$. Assuming rational $abc$, for every
$\eta>0$ and $P\in C(\Q)\setminus\tilde D$,
\[
 h_{K_C+\tilde D}(P)\le N^{(1)}(\tilde D,P)+\eta h_{D_\infty}(P)+O_{f,\eta}(1).
\]
\end{proposition}
\begin{proof}
The ramification divisor is $f^*D-\tilde D$, so Riemann--Hurwitz
gives the asserted equivalence. After excluding finitely many primes we can extend the curves and the
map to smooth proper models of the curves and a finite map between them,
with the support of the inverse image of $D$ equal to the support of
the closure of $\tilde D$. Indeed, the map and the divisor identity
$f^*D=\sum_{Q\in\operatorname{supp}\tilde D} e_Q[Q]$, with $e_Q$ the
ramification index at $Q$, spread out after inverting finitely many primes.
Reduction commutes with this map. Hence at every remaining prime,
$f(P)$ reduces into $D$ exactly when $P$ reduces into $\tilde D$.
Each excluded prime changes the truncated count by at most its logarithm.
By functoriality,
\[
 h_{K_C+\tilde D}(P)=h_{K_X+D}(f(P))+O_f(1),\qquad
 h_{D_\infty}(P)=h(f(P))+O_f(1).
\]
Apply \eqref{truncated} at $f(P)$ with $\min(\eta,1/2)$ and use
that $h_{D_\infty}$ is bounded below.
\end{proof}

Choosing a Belyi map over $\Q$ on a curve of genus $g\ge2$ recovers Elkies's
deduction of Mordell from
$abc$ \cite{elk,vf}. Indeed, $N^{(1)}(\tilde D,P)\le h_{\tilde D}(P)+O(1)$, since
the ordinary finite local multiplicities dominate the truncated ones
and the archimedean local height of an effective divisor is bounded below.
Subtracting $h_{\tilde D}(P)$ gives
$h_{K_C}(P)\le\eta h_{D_\infty}(P)+O_{f,\eta}(1)$.
Taking $\eta=1/m$ with $m(2g-2)>\deg f$ bounds the height attached to
$mK_C-D_\infty$. This divisor has positive degree, so only finitely
many rational points have bounded height. The omitted divisor adds
only finitely many points.

\section{Four marked points and Farey triangles}\label{sec:farey}
There are two ways in which a modular transformation enters the
description of a triple. Changing the marking of
a four-punctured sphere permutes the three entries up to signs.
Acting on the lattice column $(a,b)^t$ can change even their prime
divisors. A Farey triangle lets us keep the fourth point fixed and
follow the three points against which we test its reduction.

\subsection*{The two actions}
The quotient of the torus by $x\mapsto-x$ is a sphere. The quotient
map is branched over the images of the four points of order dividing two. The
cat map fixes
the origin and cycles the other three points. Its expanding and
contracting measured foliations descend with a one-prong singularity
at each marked point and scale factors $\lambda^{\pm1}$, where
$\lambda=(3+\sqrt5)/2$. This gives a pseudo-Anosov representative
on the punctured sphere.

\paragraph{The lift of the two half-twists.}
Adjoin $\infty$ to the plane of Figure~\ref{fig:curve} and take the
double cover branched at $1,2,3,\infty$, with the point over $\infty$
as origin. The inverse images of $[2,3]$ and $[1,2]$ are simple closed
curves meeting once over $2$. Their classes $e_1,e_2$ form a basis of
first homology. Each half-twist lifts to a Dehn twist about the inverse
image of its interval \cite[p.~2060]{HKM}. Choose the lifts fixing the
complement of the lifted supporting disks pointwise. Orient the curves
so that the first twist sends $e_1$ to $e_1+e_2$ and fixes $e_2$.
The second twist has opposite handedness and the order of the two
curves in the intersection pairing is reversed. Thus it sends $e_2$
to $e_2+e_1$ and fixes $e_1$. The matrices in order of application
are $\opL,\opR$, and their product is $A=\opR\opL$. The motion
in \cite[Figs.~3--5]{Thif} is the mirror image of this one.

The initial loop bounds a small neighborhood of $[2,3]$. Its inverse
image consists of the two boundary circles of an annulus with core
representing $e_1$. Up to sign each lift therefore starts at $(1,0)^t$.
The first half-twist gives $(1,1)^t$, the root of
Figure~\ref{fig:triple-tree}. The next step is $\opR$, so from the
root the path is the left-right reflection of the highlighted path.
After $n$ complete iterations the column is
\[
 A^n e_1=(F_{2n+1},F_{2n})^t,
 \qquad F_0=0,\quad F_1=1,\quad F_{k+2}=F_{k+1}+F_k,
\]
as follows by induction.

\paragraph{Reading the drawing.}
To see the order of the strands, represent the upper half-plane
compactified along its boundary by a square with corners
$1,2,3,\infty$ at $(0,0),(1,0),(1,1),(0,1)$, respectively.
Glue a second square along the boundary for the lower half-plane.
Unfolding by reflections gives the torus with periods $(2,0),(0,2)$,
with the origin translated to the corner over $\infty$.
In these coordinates $e_1$ points up and $e_2$ points right.
Indeed, the counterclockwise interchange carries the arc from $2$ to
$3$ to an arc from $1$ to $3$ above $2$, the ascending diagonal.
The two twists are represented up to isotopy by the shears
$(x,y)\mapsto(x+y-1,y)$ and $(x,y)\mapsto(x,y+x)$.
For the first, one can concentrate the shear near $y=0$ by replacing
$y-1$ on $[0,1]$ by a function rising from $-1$ to $0$ near $0$
and then constant, extending by reflection modulo $2$. For the second,
concentrate the rise of $x$ from $0$ to $1$ near $x=1$.
These deformations keep the images of the four corners fixed.

Thus the initial vertical loop may be followed using straight lines.
For a primitive positive column $(a,b)^t$ the direction in the square
is $(b,a)$. The two lifted lines together are given by
$ax-by\in\Z+\tfrac12$ in the unfolded plane, since the initial lines
are $x\in\Z+\tfrac12$ and the shears have integral translations.
In the upper square these segments separate $2$ from $\infty$.
They give $a+b$ nested arcs over $2$. In the lower square the reflected
equation is $ax+by\in\Z+\tfrac12$. For $a\ge b$, the $b$ levels
below $b$ join the left side to the bottom and give the arcs under
$1$. The remaining $a$ levels join the bottom or right side to the top,
giving the arcs under $3$. In particular $A^3e_1=(13,8)^t$ gives
Figure~\ref{fig:curve}(a). Reflecting the drawing exchanges the two
half-planes, as in the separate example with $(a,b)=(16,9)$ in
Figure~\ref{fig:curve}(b).

\paragraph{The cross-ratio.}
Normalizing the first three of four ordered points to $0,1,\infty$
identifies $M_{0,4}$ with $\mathbb P^1(\mathbb C)\setminus D$.
The coordinate $t$ of the fourth point is the cross-ratio. The
corresponding double cover of the sphere has the Legendre equation
\[
 E_t:\quad y^2=x(x-1)(x-t).
\]
Choosing the point over $\infty$ as origin identifies the other three
branch points with the images of the nonzero points of order two.
Their ordering determines a level-two structure, giving the classical
identification $M_{0,4}\simeq\mathbb H/\Gamma(2)$, where $\Gamma(2)$
is the kernel of reduction modulo two in $\SL_2(\Z)$.

A change of marking acts on the cross-ratio through
$\SL_2(\mathbb F_2)\simeq S_3$. The six transformations are generated
by $t\mapsto1-t$ and $t\mapsto1/t$. For $t=u/v$ they permute the signed
entries $(u,v-u,-v)$ up to an overall sign and hence preserve the
height $H_D$ and radical $R_D$ defined below. In particular,
$A^3\equiv I\pmod 2$, so the third iterate acts trivially on the
cross-ratio.

On the lattice, $\opL(a,b)^t=(a,c)^t$, so $M$ acts on $t=a/c$
by $g_M=\opL M\opL^{-1}$. Thus
\[
 g_{\opL}(t)=\frac{t}{1+t},\qquad g_{\opR}(t)=\frac1{2-t},\qquad
 g_A(t)=\frac{t+1}{t+2}.
\]
For example, $g_A(1/9)=10/19$ changes the radical from $6$ to $570$.
Here $t$ is a rational boundary point of $\mathbb H$. The same number
as a cross-ratio specifies an interior point of $M_{0,4}$.

\subsection*{Transport of the marked points}
For rational points $x,y$ write $[x,y]$ for the absolute determinant
of their primitive columns. A Farey triangle is a triple of vertices
with pairwise determinants of absolute value one. These triangles
are precisely the translates of $D$ under $G=\PSL_2(\Z)$. Indeed,
two columns form a basis in which the third has coefficients $\pm1$.
Choose signs to make it their sum and order the basis to give determinant
one. For a rational point $P\notin T$ put
\[
 H_T(P)=\max_{x\in T}[P,x],\qquad
 R_T(P)=\rad\Bigl(\prod_{x\in T}[P,x]\Bigr).
\]

\begin{proposition}\label{fareytransport}
For $g\in G$ and $P\notin T$,
\[
 H_{gT}(gP)=H_T(P),\qquad R_{gT}(gP)=R_T(P).
\]
Rational $abc$ is equivalent to
$H_T(P)\le K_\varepsilon R_T(P)^{1+\varepsilon}$ for all Farey
triangles $T$ and all rational $P\notin T$, with the same constant as
in \eqref{abc}.
\end{proposition}
\begin{proof}
A unimodular matrix preserves primitivity and absolute determinants, which gives
the two identities. To prove the equivalence, carry $T$ to $D$. For $P=[u:v]$ the
three absolute determinants at $D$ are $|u|$, $|v-u|$ and $|v|$. They form a
primitive triple after ordering, since the signed entries
sum to zero, and its largest entry is $H_D$. Conversely, every primitive triple
occurs with $T=D$ and $P=[a:c]$.
\end{proof}

The determinants also count intersections of curves. Use the
coordinates $(a,c)^t=\opL(a,b)^t$ to label directions. For a rational
direction $x$ let $\gamma_x$ be the projection of a straight closed
geodesic of that direction avoiding the four points of order dividing
two. Write $i$ for the minimum number of transverse intersections
among representatives of two isotopy classes. Then
\[
 i(\gamma_x,\gamma_y)=2[x,y].
\]
Indeed, for distinct directions the two lifts of each curve give
four pairs, each meeting in $[x,y]$ points. The absolute algebraic
intersection number gives the same lower bound for every pair
after isotopy. Each intersection downstairs has two preimages.
For equal directions take disjoint parallel representatives.
Thus for $P=[a:c]$ the intersections with $\gamma_0,\gamma_1,\gamma_\infty$
number $2a,2b,2c$, respectively. Equivalently, with $P_*=[1:2]$,
\[
 \tfrac12 i(\gamma_{P_*},\gamma_{g_W^{-1}x})=[g_WP_*,x],
 \qquad x\in D.
\]
A prime divides $R_{g_W^{-1}D}(P_*)$ precisely when it divides one
of these three half-intersection numbers.

The three vertices have distinct reductions modulo two. Let $f_T$ be the unique
projectivity sending each vertex to its label in $\mathbb P^1(\mathbb F_2)$,
identified with $D$. Carrying $T$ to $D$ and then permuting $D$ shows that $f_T$
is integral of determinant $\pm1$. If $\sigma_g$ is the projectivity permuting
$D$ according to the reduction of $g$ modulo two, then
\[
 f_{gT}(gP)=\sigma_g(f_T(P)),
\]
since the two projectivities agree on $T$. Thus the normalized fourth
point changes by a permutation preserving height $H_D$ and radical
$R_D$. To compare this permutation with the change of marking, let
$\lambda_{\rm mod}:\mathbb H\to M_{0,4}$ be the modular function
in the cross-ratio coordinate, and write
$\lambda_{\rm mod}(M\tau)=s_M(\lambda_{\rm mod}(\tau))$.
The two homomorphisms $M\mapsto s_M$ and $M\mapsto\sigma_{g_M}$
have kernel $\Gamma(2)$. For the former this follows from the faithful
action of $\SL_2(\mathbb F_2)$ on the three nonzero points of order two.
For the latter it follows from $g_M=\opL M\opL^{-1}$ and the normality
of $\Gamma(2)$. Thus both induce isomorphisms
$\SL_2(\mathbb F_2)\to S_3$. Every automorphism of $S_3$ is inner,
since it permutes the three transpositions and every such permutation
is realized by conjugation. Hence a single permutation $\pi$ of $D$
satisfies $\sigma_{g_M}=\pi s_M\pi^{-1}$ for all $M$.

\subsection*{Hyperbolic displacement}
Fix the root $P_*=[1:2]$ and put $T_W=g_W^{-1}D$.
For example, $T_A=\{-1,-2,\infty\}$. Write $d_{\mathbb H}$ for
distance in the metric $|dz|/\operatorname{Im}z$.

Two triangles are adjacent if they share a side. The dual graph of
the Farey tessellation has a vertex for each triangle and an edge for
each adjacent pair. It is connected, since a compact segment joining
interior points crosses only finitely many sides. Each side separates
the upper half-plane into two regions, so removing its dual edge
disconnects the graph. Thus the dual graph is a tree.

\begin{proposition}\label{prop:component}
Delete the edge joining $D$ to $D'=\{0,1/2,1\}$ in the dual Farey tree.
The map $Wo\mapsto T_W$ is an isomorphism of rooted trees from the
tree of positive primitive triples onto the component containing $D$,
rooted at $D$.
\end{proposition}
\begin{proof}
The two triangles
\[
 T_{\opL}=\{-1,0,\infty\},\qquad T_{\opR}=\{1,2,\infty\}
\]
are distinct and adjacent to $D$. Since
\[
 T_{\opL W}=g_W^{-1}T_{\opL},\qquad T_{\opR W}=g_W^{-1}T_{\opR},
\]
the two children of a vertex correspond to distinct triangles
adjacent to $T_W$. For either generator $S$ we have
$g_S D=\{0,1/2,1\}$. Thus if $W=SV$, the preceding triangle
$T_V=g_W^{-1}\{0,1/2,1\}$ is the third neighbor of $T_W$.
Consequently a path from the root never backtracks. Two distinct
paths from the root cannot end at the same triangle, since the dual
graph is a tree. At $D$ the two children exhaust the remaining
neighbors, and at every other triangle they exhaust the neighbors
other than its parent. Induction on distance from $D$ proves surjectivity.
\end{proof}

\begin{figure}[htbp]
\centering
\begin{tikzpicture}[scale=2.38,font=\small]
\definecolor{branch}{RGB}{0,111,104}
\definecolor{cut}{RGB}{163,57,29}
\fill[branch!7] (-2,2.05)--(-2,0)
  \foreach \x in {-2,-1,0,1,2}{arc[start angle=180,end angle=0,radius=.5]}
  --(3,2.05)--cycle;
\foreach \x in {-2,...,3}{
 \draw[black!65] (\x,0)--(\x,2.05);
 \node[below] at (\x,0) {$\x$};}
\foreach \x in {-2,...,2}{
 \draw[black!65] (\x,0) arc (180:0:.5);
 \foreach \u in {0,.5}{\draw[black!45] (\x+\u,0) arc (180:0:.25);}}
\draw[black!65] (-2.13,0)--(3.13,0);
\foreach \x/\lab in {-.5/{-\frac12},.5/{\frac12},1.5/{\frac32}}{
 \node[below] at (\x,0) {$\lab$};}
\draw[branch,very thick] (-1.5,1)--(2.5,1);
\foreach \x in {-.5,1.5}{
 \draw[branch,very thick] (\x,1)--(\x,.375);
 \fill[branch] (\x,.375) circle(.034);}
\draw[cut,dashed,thick] (.5,1)--(.5,.375);
\draw[cut,very thick] (.435,.57)--(.565,.70) (.435,.70)--(.565,.57);
\fill[cut] (.5,.375) circle(.034);
\foreach \x/\lab in {-1.5/{T_{\mathsf R\mathsf L}},-.5/{T_{\mathsf L}},.5/{D},1.5/{T_{\mathsf R}},2.5/{T_{\mathsf L\mathsf R}}}{
 \fill[branch] (\x,1) circle(.038);
 \node at (\x,1.32) {$\lab$};}
\node at (.5,1.82) {$\uparrow\,\infty$};
\node[font=\scriptsize,fill=white,inner sep=0.5pt,text=branch] at (-.5,.206) {$T_{\mathsf L^2}$};
\node[font=\scriptsize,fill=white,inner sep=0.5pt,text=branch] at (1.5,.206) {$T_{\mathsf R^2}$};
\node[font=\scriptsize,fill=white,inner sep=0.5pt,text=cut] at (.5,.206) {$D'$};
\end{tikzpicture}
\caption{The first three levels of the tree in Proposition~\ref{prop:component}.
The vertical lines meet at the ideal vertex $\infty$. The dashed edge
from $D$ to $D'$ is deleted. The first two steps of the highlighted
path in Figure~\ref{fig:triple-tree} go from $D$ to $T_{\opL}$ and then
to $T_{\opR\opL}=T_A$ on the far left.}
\label{fig:farey}
\end{figure}
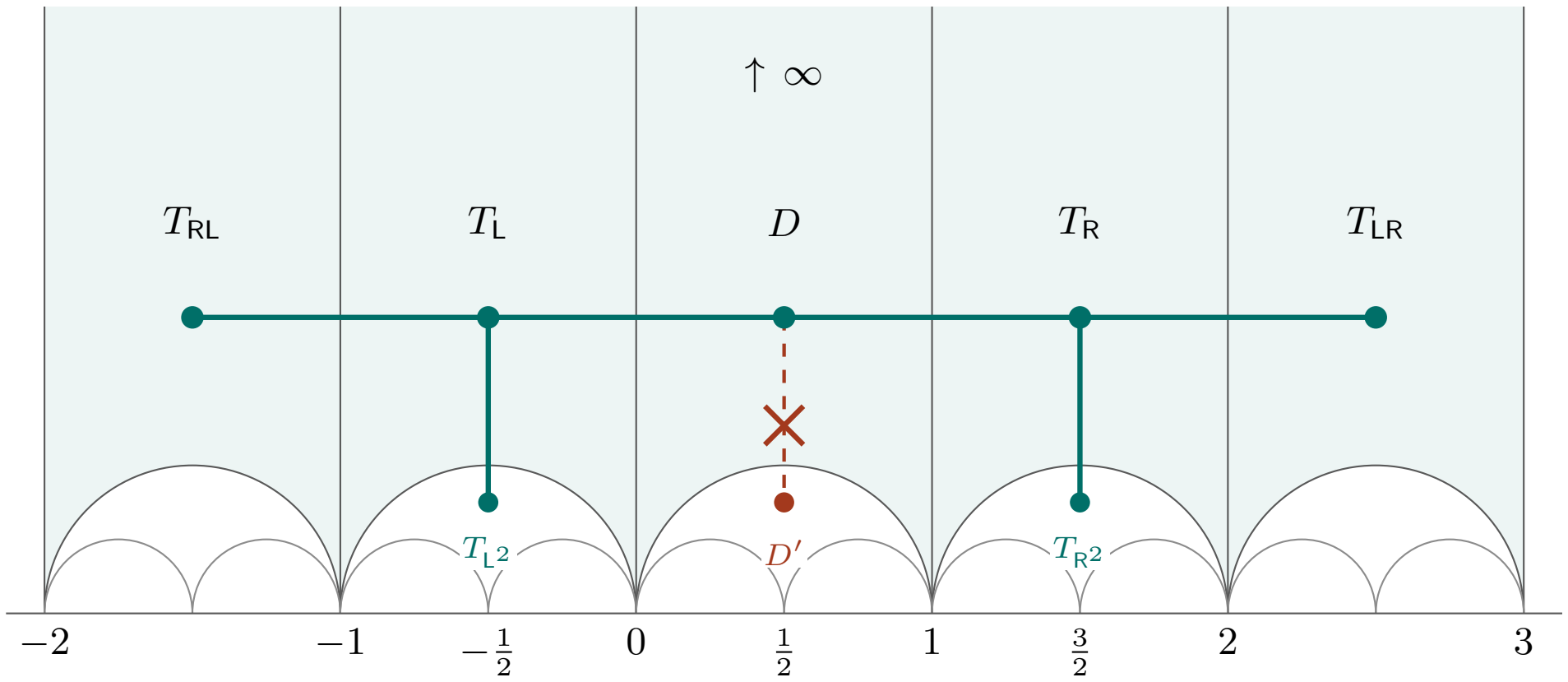

\begin{theorem}[A hyperbolic formulation of rational
$abc$]\label{thm:hyperbolic-abc}
For each finite word $W$ in $\opL,\opR$, the empty word included, put
$(a_W,b_W)^t=W(1,1)^t$ and $c_W=a_W+b_W$. Rational $abc$ is equivalent to the
following assertion: for every $\varepsilon>0$ there exists a constant
$C_\varepsilon$ such that for every $W$,
\begin{equation}\label{eq:hyperbolic-abc}
 \tfrac12 d_{\mathbb H}(i,g_W^{-1}i)
 \le (1+\varepsilon)\log\rad(a_W b_W c_W)+C_\varepsilon.
\end{equation}
The radical in this inequality has the geometric expression
\[
 \log\rad(a_W b_W c_W)
 =\log R_{T_W}(P_*)
 =\sum_{\ell:\,\overline{P_*}\,\in\,\overline{T_W}}\log \ell,
\]
where the bars denote projective reduction at the prime $\ell$.
\end{theorem}
\begin{proof}
Since $g_WP_*=[a_W:c_W]$, Proposition~\ref{fareytransport}
identifies the three determinants at $P_*$ with $a_W,b_W,c_W$.
A prime divides a determinant precisely when its two columns agree
projectively modulo that prime. This proves the formula for the radical.

The entries of $W$ are nonnegative and sum to $c_W$. Hence the
Frobenius norm satisfies
\[
 c_W^2/4\le\|W\|_F^2=2\cosh d_{\mathbb H}(i,Wi)\le c_W^2,
\]
where the equality follows from the hyperbolic distance formula.
As $e^d\le2\cosh d\le2e^d$ for $d\ge0$, half this displacement
differs from $\log c_W$ by at most $\tfrac32\log2$. Conjugation
replaces $i$ by $z_0=\opL^{-1}i$, and the triangle inequality gives
\[
 \left|\tfrac12 d_{\mathbb H}(i,g_W^{-1}i)-\log c_W\right|
 \le \tfrac32\log2+d_{\mathbb H}(i,z_0)
 =\tfrac32\log2+\log\lambda .
\]
The bound is uniform and every primitive triple occurs by
Proposition~\ref{prop:tree}. Taking logarithms in \eqref{abc}
therefore gives the equivalence.
\end{proof}

The fixed base point is essential to this comparison with $\log c_W$.
The translation length of an isometry $g$ is
$\inf_{z\in\mathbb H}d_{\mathbb H}(z,gz)$. For $W=\opL^m$ the translation
length is zero whereas $c_W=m+2$.

\subsection*{A closed geodesic on the modular curve.}
For the cat matrix the displacement estimate has a geometric
interpretation along its axis. In the upper half-plane coordinate $z$, the map
$A(z)=(2z+1)/(z+1)$ fixes the endpoints $(1\pm\sqrt5)/2$.
Sending the repelling and attracting endpoints to $0$ and $\infty$
conjugates $A$ to $z\mapsto\lambda^2 z$. Its translation length is
therefore $2\log\lambda$. Since $A$ has order three modulo two,
$A^3$ is the first positive power in $\Gamma(2)$. The segment from
a point on the axis to its image under $A^3$ thus projects to a
closed geodesic of length $6\log\lambda$ on $M_{0,4}$. Conjugation
by $\opL$ carries this axis to that of $g_A$ and preserves the length.
The growth rate of the triples in the next section is half the translation
length of $A$.

\section{Periodic branches, Fibonacci radicals and the cat map}\label{sec:periodic}

\subsection*{Radicals along periodic branches}
Let $M$ be a word containing both letters and write
$\lambda_M>1$ for its larger eigenvalue. For a fixed primitive triple
$w=(a,b,c)$ and $P=[a:c]$, put $M^nw=(a_n,b_n,c_n)$.
Then $g_{M^n}P=[a_n:c_n]$, so
\[
 H_{T_{M^n}}(P)=c_n,\qquad
 R_{T_{M^n}}(P)=\rad(a_nb_nc_n).
\]
Applying \eqref{abc} to the triple as a whole gives a lower bound for
its radical. The recurrence satisfied by each entry lets us apply
\eqref{abc} three times and determine the growth rate exactly.
The argument uses the same principle as the estimates of Ribenboim
and Walsh for binary recurrences \cite{RW}. We give the proof for
arbitrary positive initial pairs arising here.

\begin{theorem}\label{thm:periodic}
Assume rational $abc$. For every strictly positive matrix
$M\in\SL_2(\Z)$ and every primitive triple $w$, each of the sequences
$x_n=a_n,b_n,c_n$ satisfies
\[
 \lim_{n\to\infty}\frac{\log\rad(x_n)}{n}=\log\lambda_M.
\]
Consequently
\[
 \lim_{n\to\infty}\frac{\log R_{T_{M^n}}(P)}{n}=3\log\lambda_M,
 \qquad \lim_{n\to\infty}q(a_n,b_n,c_n)=\frac13.
\]
\end{theorem}
\begin{proof}
Write $t=\operatorname{tr}M\ge3$ and $\Delta=t^2-4$.
Cayley--Hamilton gives $x_{n+2}=t x_{n+1}-x_n$ for each entry.
Thus $x_n=\alpha\lambda_M^n+\beta\lambda_M^{-n}$, with
$\lambda_M=(t+\sqrt{\Delta})/2$. Since $x_n$ is a positive integer
for every $n$, the coefficient $\alpha$ is positive. Substitution of
the recurrence shows that the integer
\[
 Q=x_{n+1}^2-tx_nx_{n+1}+x_n^2
\]
is independent of $n$. It cannot vanish, since $x_{n+1}/x_n$ is
rational and $(t-1)^2<\Delta<t^2$.
Put $y_n=2x_{n+1}-tx_n$. Completing the square gives
\[
 y_n^2-\Delta x_n^2=4Q,\qquad
 \frac{y_n}{x_n}\longrightarrow 2\lambda_M-t=\sqrt\Delta.
\]
For all sufficiently large $n$, the three positive integers
$y_n^2,\Delta x_n^2,4|Q|$ form a sum after reordering.
Their common divisor divides $4|Q|$. After dividing it out, the
largest entry is at least $\Delta x_n^2/(4|Q|)$ and the radical of
the product divides $\rad(4|Q|\Delta x_n|y_n|)$. Hence
\[
 \frac{\Delta x_n^2}{4|Q|}
 \le K_\varepsilon
 \bigl(\rad(4|Q|\Delta)\rad(x_n)|y_n|\bigr)^{1+\varepsilon}.
\]
Since $|y_n|/x_n$ is bounded, this gives
$\rad(x_n)\ge C x_n^{2/(1+\varepsilon)-1}$ for some $C>0$
depending on $\varepsilon$, $M$ and the initial data.
Now $\log x_n/n\to\log\lambda_M$. Take logarithms, divide by $n$,
and let $\varepsilon$ decrease to zero, using $\rad(x_n)\le x_n$
for the upper bound. The three entries remain pairwise coprime,
so their radicals multiply. This proves both remaining limits.
\end{proof}

\begin{corollary}\label{cor:branch}
Assume rational $abc$. On every eventually periodic branch whose
repeating block contains both letters, the quality tends to $1/3$
along the full sequence of vertices.
\end{corollary}
\begin{proof}
Let $w$ be the vertex at the end of the initial segment and let
$S_1,\ldots,S_k$ be the repeated operations in chronological order.
Set $M=S_k\cdots S_1$, $U_0=I$, and $U_j=S_j\cdots S_1$ for
$1\le j<k$. At step $nk+j$ after $w$ the vertex is
\[
 U_jM^nw=(U_j M U_j^{-1})^n U_jw.
\]
The conjugate is the cyclic product
$U_j S_k\cdots S_{j+1}$, a positive word containing both letters.
Apply Theorem~\ref{thm:periodic} to each of the finitely many
residue classes $j$. They all give the same limit.
\end{proof}

The dependence on $Q$ in the proof illustrates why these estimates
do not give a bound uniform over the tree. The left branch studied
in Section~\ref{sec:branch} has a repeating block of one letter and
is excluded from the corollary.

\subsection*{The orbit of the cat map}
For $M=A$ the contribution of each prime can be described separately.
At a fixed prime $\ell$, the contribution to $\log R_{T_{A^n}}(P)$
is $\log\ell$ if $g_A^n P$ reduces to a point of $D$ and zero
otherwise. This contribution is periodic in $n$, since $g_A$
permutes $\mathbb P^1(\mathbb F_\ell)$. At $\ell=2$ it is always
$\log 2$, since the three vertices exhaust the projective line.

At the root the entries are consecutive Fibonacci numbers. The
corresponding Lucas numbers also occur in the count of fixed points
on the torus.

\subsection*{Individual radicals}
Put $\phi=(1+\sqrt5)/2$, $\psi=-1/\phi$ and
$B=\left(\begin{smallmatrix}1&1\\1&0\end{smallmatrix}\right)$.
Then $B^2=A$ and $\phi^2=\lambda$. For the Fibonacci sequence
$F_0=0$, $F_1=1$, $F_{m+2}=F_{m+1}+F_m$, induction gives
\[
 B^m=\begin{pmatrix}F_{m+1}&F_m\\ F_m&F_{m-1}\end{pmatrix},
 \qquad L_m=\operatorname{tr}(B^m)=\phi^m+\psi^m\quad(m\ge1).
\]
These Lucas numbers and $\sqrt5 F_m=\phi^m-\psi^m$ satisfy
\begin{equation}\label{pell}
 L_m^2-5F_m^2=4(-1)^m.
\end{equation}
In the basis $(\phi,1)$ of $\Z[\phi]$, the matrix $B$ represents
multiplication by $\phi$. Since $\phi^m=(L_m+\sqrt5 F_m)/2$,
identity \eqref{pell} expresses the equality
$N_{\Q(\sqrt5)/\Q}(\phi^m)=(-1)^m$.

The next proposition follows from a theorem of Ribenboim and
Walsh \cite{RW} on the powerful parts of terms in binary recurrence
sequences (see also \cite[assertion~(4.6)]{rib}). Indeed, the powerful
part of $k$ is the product of the prime powers $p^{\ord_p(k)}$
with $\ord_p(k)\ge2$, and it bounds $k/\rad(k)$ from above.
We give a short direct proof using \eqref{pell}.

\begin{proposition}\label{radprop}
Assume rational $abc$. For every $\delta>0$ there is a constant $C_\delta>0$
such that for all $m\ge1$,
\[
 \rad(F_m)\ge C_\delta F_m^{1-\delta},\qquad
 \rad(L_m)\ge C_\delta L_m^{1-\delta}.
\]
\end{proposition}
\begin{proof}
Rearrange \eqref{pell} as a sum of positive integers and divide
by their common divisor, which divides $4$. Applying \eqref{abc} gives
\[
 \frac{\max(5F_m^2,L_m^2)}4\le K_\varepsilon
 \bigl(10\rad(F_m)\rad(L_m)\bigr)^{1+\varepsilon}.
\]
Since $F_m\le L_m\le3F_m$, bounding either radical by its argument
gives a lower bound for the other with exponent
$2/(1+\varepsilon)-1$. This tends to one as $\varepsilon\downarrow0$.
\end{proof}

Now $(1,1)^t=B(1,0)^t$, so $A^no=(F_{2n+2},F_{2n+1},F_{2n+3})$.
The entries are pairwise coprime and each has logarithm
$n\log\lambda+O(1)$. Their radicals therefore multiply, giving
under rational $abc$
\[
 \lim_{n\to\infty}\frac{\log R_{T_{A^n}}(P_*)}{n}=3\log\lambda.
\]

\subsection*{Periodic points and cyclic covers}
On the torus the matrix $A$ induces the automorphism $\bar A$.
Its periodic points are precisely the torsion points. Indeed,
$A$ permutes each finite group $(\Z/N\Z)^2$ of $N$-torsion points,
and every fixed point of $\bar A^n$ has a rational representative
because $(A^n-I)^{-1}$ has rational entries. For a general treatment
of toral endomorphisms and their restrictions to finite lattices,
see Baake, Roberts and Weiss \cite{BRW}.

For $N\ge2$ the formula for $B^m$ identifies the order of $B$ modulo $N$ with
the Pisano period $\pi(N)$, the return time of $(F_m,F_{m+1})$
to $(0,1)$ modulo $N$. Thus $\ord_N(A)=\pi(N)/\gcd(2,\pi(N))$.
To count the fixed points of an iterate, we use the eigenvalues of $A$.

\begin{theorem}\label{main}
Let $\Phi_n=\#\Fix(\bar A^n)$ be the number of points whose least period under
$\bar
A$ divides $n$. For every $n\ge1$,
\[
 \Phi_n=\lambda^n+\lambda^{-n}-2
 =\begin{cases}L_n^2,& n\text{ odd},\\5F_n^2,& n\text{ even}.\end{cases}
\]
Consequently $\log\Phi_n/n\to\log\lambda$. Assuming rational $abc$,
\[
 \lim_{n\to\infty}\frac{\log\rad(\Phi_n)}{n}
 =\tfrac12\log\lambda,\qquad
 \lim_{n\to\infty}\frac{\log\rad(\Phi_n)}{\log \Phi_n}=\tfrac12,
\]
where the second quotient is defined for $n\ge2$, since $\Phi_1=1$.
\end{theorem}
\begin{proof}
For $M=A^n-I$ the group of fixed points of $\bar A^n$ is $M^{-1}\Z^2/\Z^2$, and
multiplication by $M$ identifies it with $\Z^2/M\Z^2$, of order $|\det M|$. Taking
eigenvalues gives the first formula. Also $\Phi_n=(\phi^n-\phi^{-n})^2$, and
$\phi^n-\phi^{-n}$ equals $L_n$ for odd $n$ and $\sqrt5 F_n$ for even $n$.

For odd $n$, $\rad(\Phi_n)=\rad(L_n)$; for even $n$, the ratio of $\rad(\Phi_n)$
to
$\rad(F_n)$ is $1$ or $5$. Both $\log F_n$ and $\log L_n$ equal $n\log\phi+O(1)$.
Proposition~\ref{radprop} and the elementary upper bound $\rad(k)\le k$ prove both
limits.
\end{proof}

In particular $\rad(\Phi_n)\le\sqrt{5\Phi_n}$ unconditionally.
The factor $1/2$ comes from the square in the fixed point count,
whereas the three coprime entries of the root orbit each contribute
a full $\log\lambda$ to its logarithmic growth rate.

\begin{proposition}
Let $M_n$ be the $n$-fold cyclic cover of the figure-eight knot complement
obtained
by reducing the fibration homomorphism $\pi_1\to\Z$ modulo $n$. The torsion
subgroup
of $H_1(M_n;\Z)$ has order $\Phi_n$.
\end{proposition}
\begin{proof}
The knot complement fibers over the circle with fiber a punctured torus and
monodromy acting by $A$ on first homology, up to the choice of basis and
orientation
\cite{rol}. The cover $M_n$ is the mapping torus of the $n$th power of the
monodromy. Abelianizing the semidirect product of the fiber group with $\Z$ gives
$H_1(M_n;\Z)\simeq\Z\oplus\Z^2/(A^n-I)\Z^2$, whose finite summand has the order
computed above. Replacing $A$ by its inverse gives an isomorphic cokernel.
\end{proof}

Thus, under rational $abc$, the logarithm of the radical of the
torsion order grows at half the rate of the logarithm of the order
itself.

The same calculation applies to the closed torus bundle with
monodromy $A^n$, since puncturing the torus does not change its
first homology. The closed bundle carries Sol geometry, whereas
the punctured torus bundle carries a complete hyperbolic metric
of finite volume. Thus the same homological torsion occurs in
two distinct Thurston geometries.

\section{Further arithmetic and geometric connections}\label{sec:connections}

\subsection*{Wall's question and the cat map.}
How does the order of the permutation induced by $A$ change when
we pass from the $\ell$-torsion of the torus to its $\ell^2$-torsion?
For an odd prime $\ell$, the Pisano periods $\pi(\ell)$ and
$\pi(\ell^2)$ are even, since $\det B=-1$. Thus
\[
 \ord_{\ell^2}(A)=\ord_\ell(A)
 \quad\Longleftrightarrow\quad
 \pi(\ell^2)=\pi(\ell).
\]
Wall's question asks whether this equality can ever occur
\cite{kl}. Such a prime is called a Wall--Sun--Sun prime.
If $r=\ord_\ell(A)$, write $A^r=I+\ell U$ with $U$ integral.
Then $(I+\ell U)^\ell\equiv I\pmod{\ell^2}$, so the order either
stays the same or increases by a factor of $\ell$.
For a related result on linear recurrences, Peng \cite{peng}
proves, under $abc$ over number fields, that the period increases
for infinitely many prime ideals on passing to their squares.
Theorems~\ref{thm:periodic} and~\ref{main} use only rational $abc$ for its radical estimates.

\subsection*{The Frey curve and the Farey triangle.}
For a primitive triple $(a,b,c)$ consider the elliptic curve
\[
 E:\quad y^2=x(x-a)(x+b).
\]
The coordinate $u=(a-x)/c$ sends the four branch points
$a,-b,\infty,0$ of the double cover to $0,1,\infty,a/c$.
Thus the fourth point of Section~\ref{sec:farey} occurs naturally
on the quotient of $E$ by $P\mapsto-P$.

The displayed equation has discriminant $16(abc)^2$ and
$c_4=16(a^2+ab+b^2)$. At an odd prime dividing $abc$ exactly one
entry vanishes modulo the prime, so $c_4$ is a unit. The reduction
is multiplicative there and good at every other odd prime
\cite{sil}. For the triple associated with $W$, write $N_W^{\rm odd}$
for the odd part of the conductor. Theorem~\ref{thm:hyperbolic-abc}
now gives
\[
 N_W^{\rm odd}
 =\prod_{\substack{\ell\mid a_W b_W c_W\\ \ell\ne 2}}\ell
 =\prod_{\substack{\ell\ne 2\\
           \overline{P_*}\,\in\,\overline{T_W}}}\ell
 =\tfrac12 R_{T_W}(P_*).
\]
Indeed, one entry of every primitive triple is even. Hence replacing
the radical by $N_W^{\rm odd}$ in \eqref{eq:hyperbolic-abc} changes
the right-hand side by a constant independent of $W$.

\subsection*{Two maps on the quotient sphere.}
Both the cat map and multiplication by two on an elliptic curve
commute with $P\mapsto-P$. The former induces the pseudo-Anosov
homeomorphism of Section~\ref{sec:farey}. No complex structure on
the torus makes $A$ a holomorphic group endomorphism, since such an
endomorphism lifts to complex scalar multiplication, whose two eigenvalues as a
real-linear map have equal modulus. For $A$ these moduli
are $\lambda$ and $\lambda^{-1}$.

Doubling, on the other hand, induces a rational Latt\`es map $F$ of
degree four. If $q:E\to E/\{\pm1\}$ is the quotient, then
$F\circ q=q\circ[2]$. Since $q$ branches precisely at $E[2]$ and
doubling is unramified, $q(P)$ is critical for $F$ exactly when
$2P\in E[2]$ and $P\notin E[2]$. The three critical values are
therefore the images of the nonzero points of order two. All three
map to $q(O)$, where $O$ is the identity. Thus the postcritical set
is precisely the four marked points with which we began.

\section*{Acknowledgment}
OpenAI's ChatGPT was used to assist with the exposition, check
calculations, and locate references. Anthropic's Claude was used
to review an earlier draft and suggest revisions. ChatGPT also suggested
the extension to periodic branches in Section~\ref{sec:periodic} and
assisted with its proof and the Farey diagram.

\end{document}